\documentclass[11pt,reqno,a4paper]{amsart}
\usepackage[width=155mm,height=238mm,centering,headheight=14pt]{geometry}

\usepackage{mathtools}
\usepackage{color}

\usepackage{amssymb}
\usepackage[hidelinks,pdfencoding=auto]{hyperref}
\hypersetup{pdftitle={A cyclic trace formula and the classification of Hopf algebras of prime dimension},pdfauthor={Weizhao Lu, Xiangqian Guo, Yunnan Li},pdfkeywords={Hopf algebra, prime dimension, Brauer trace, regular character}}
\newtheorem{theorem}{Theorem}[section]
\newtheorem{corollary}[theorem]{Corollary}
\newtheorem{proposition}[theorem]{Proposition}
\newtheorem{lemma}[theorem]{Lemma}
\theoremstyle{remark}
\newtheorem*{remark}{Remark}
\numberwithin{equation}{section}
\DeclareMathOperator{\Tr}{Tr}
\DeclareMathOperator{\BTr}{BrTr}
\DeclareMathOperator{\End}{End}
\DeclareMathOperator{\Hom}{Hom}
\DeclareMathOperator{\im}{im}
\DeclareMathOperator{\rad}{rad}
\DeclareMathOperator{\id}{id}
\DeclareMathOperator{\ord}{ord}
\newcommand{\F}{\mathbb F}
\newcommand{\Q}{\mathbb Q}
\newcommand{\Z}{\mathbb Z}
\newcommand{\cO}{\mathcal O}
\newcommand{\ten}{\otimes}
\newcommand{\eps}{\varepsilon}
\newcommand{\doi}[2]{\href{https://doi.org/#1}{\emph{#2}}}

\title[Hopf algebras of prime dimension]{A cyclic trace formula and the classification\\ of Hopf algebras of prime dimension}

\author[X. Guo]{Xiangqian Guo}
\address[Xiangqian Guo]{School of Mathematics and Information Science, Guangzhou University}
\email{guoxq@gzhu.edu.cn}

\author[Y. Li]{Yunnan Li}
\address[Yunnan Li]{School of Mathematics and Information Science, Guangzhou University}
\email{ynli@gzhu.edu.cn}

\author[W. Lu]{Weizhao Lu}
\address[Weizhao Lu]{School of Mathematics and Information Science, Guangzhou University}
\email{1112515001@e.gzhu.edu.cn}

\subjclass[2020]{Primary 16T05}
\keywords{Hopf algebra, prime dimension, Brauer trace, regular character}
\begin{document}
\begin{abstract}
Let $p$ and $q$ be distinct primes. We prove that every Hopf algebra of dimension $p$ over an algebraically closed field of characteristic $q$ is isomorphic to the group algebra of the cyclic group of order $p$. Our argument also recovers Zhu's theorem in characteristic zero by specialization. Together with the classification of Ng and Wang in characteristic $p$, these results imply that every Hopf algebra of prime dimension over any field is commutative and cocommutative. The proof uses a trace formula for Hopf algebras $H$ of dimension $N$ over $\overline{\F}_q$ with $q\nmid N$. Let $e\in H$ be the normalized regular character of $H^*$. For every finite-dimensional $H$-module $X$ and every positive integer $n$ prime to $q$, the Brauer trace of the $n$-th power of the canonical tensor acting on $X\ten H^*$ equals $N$ times the Brauer trace of the left cyclic shift on $e(X^{\ten n})$. The formula requires no semisimplicity assumption on $H$.
\end{abstract}
\maketitle
\section{Introduction}\label{sec:intro}
In his classical lecture notes \cite{Kap}, Kaplansky  conjectured that every Hopf algebra of prime dimension over an algebraically closed field is commutative and cocommutative. Write $p$ for the dimension and $q$ for the characteristic. In characteristic zero, Zhu \cite[Theorem~2]{Zhu} proved that every such Hopf algebra is a group algebra. Etingof and Gelaki \cite[Corollary~3.5]{EG} proved commutativity and cocommutativity for $q>p$. Ng and Wang \cite[Theorem~2.1]{NW} classified the Hopf algebras for $q=p$. For $0<q<p$, they proved the conjecture when $q=2$ or $p<4q$ \cite[Theorem~2.4]{NW}. For $q>2$, Etingof \cite[Corollary~8.2 and Theorem~8.6]{Et} subsequently obtained stronger lower bounds on $p$ in terms of $q$ for a possible counterexample.
\par We remove the restriction on the relative sizes of $p$ and $q$. The proof also covers characteristic zero.
\begin{theorem}\label{thm:main}
Let $H$ be a Hopf algebra of prime dimension $p$ over an algebraically closed field $k$ of characteristic different from $p$. Then $H\simeq k[C_p]$ as Hopf algebras, where $C_p$ is the cyclic group of order $p$.
\end{theorem}
Over an algebraically closed field $k$ of characteristic $p$, the three possibilities are $k[C_p]$, $k[x]/(x^p)$ and $k[x]/(x^p-x)$, with $x$ primitive in the last two cases \cite[Theorem~2.1]{NW}.
\begin{corollary}\label{cor:field}
Every Hopf algebra of prime dimension over an arbitrary field is commutative and cocommutative.
\end{corollary}
\begin{proof}
Let \(H\) be a Hopf algebra of prime dimension over a field \(k\), and let \(\overline{k}\) be an algebraic closure of \(k\). By Theorem 1.1 and [NW, Theorem 2.1], the Hopf algebra \(H\otimes_k\overline{k}\) is commutative and cocommutative. Since extension of scalars from \(k\) to \(\overline{k}\) is faithful, both commutativity and cocommutativity descend to \(H\).
\end{proof}
\par To prove Theorem~\ref{thm:main}, it suffices by specialization to treat $k=\overline{\F}_q$ for primes $q\ne p$. Let $e\in H$ be the normalized regular character of $H^*$. For an $H$-module $X$ and a positive integer $n$, we compare the $n$-th power of the canonical tensor in $H\ten H^*$ on $X\ten H^*$ with the cyclic shift on $e(X^{\ten n})$. In the semisimple case over an algebraically closed field of characteristic zero, $e$ is the normalized integral. Kashina, Sommerh\"auser and Zhu \cite[Proposition~3.2 and Corollary~2.3]{KSZ} expressed the $n$-th Frobenius--Schur indicator of $X$ both as the trace of the first operator divided by $\dim H$ and as the trace of the second.
\par Over $\overline{\F}_q$, the ordinary trace of an idempotent determines its rank only modulo $q$, whereas its Brauer trace gives the rank as an integer. For $q\nmid\dim H$ and $q\nmid n$, Theorem~\ref{thm:trace} relates the Brauer traces of the two operators without assuming semisimplicity. In Section~\ref{sec:prooftrace} we prove this identity by lifting matrices to finite quotients of a cyclotomic integer ring. No lift of the Hopf algebra is required.
\par In Section~\ref{sec:prime} we adapt the congruence argument in \cite[proofs of Lemma~3.4 and Theorem~3.4]{KSZ} to show that, when $\dim H=p\ne q$, the canonical tensor has an eigenvalue of order divisible by $p$ on $X\ten Y$ for some simple $H$-module $X$ and simple $H^*$-module $Y$. Choose such a pair minimizing $\min\{\dim X,\dim Y\}$. After interchanging $H$ and $H^*$ if necessary, we may assume that $\dim X\leq\dim Y$. Put $d=\dim X$. For a suitable power of the canonical tensor on $X\ten H^*$, every eigenvalue has algebraic multiplicity at least $d$. A cyclotomic argument shows that the eigenvalues of this power are precisely the $p$-th roots of unity, each with multiplicity $d$. These multiplicities force $H^*$ to be semisimple, and rigidity gives $d=1$.
\section{The canonical tensor and its Brauer traces}\label{sec:identity}
Unless otherwise specified, all Hopf algebras and their modules are finite-dimensional over the ground field $k$. Algebra homomorphisms preserve the unit. We use left modules and write $k$ for the trivial module afforded by the counit. Unless otherwise indicated, tensor products are over $k$ and the action on a tensor product of modules over the same Hopf algebra is diagonal. We use Sweedler notation $\Delta(h)=h_{(1)}\ten h_{(2)}$ with summation understood. For a Hopf algebra $K$ we denote its counit and antipode by $\eps_K$ and $S_K$, respectively. For a $K$-module $V$, let $\rho_V$ be its representation and $\chi_V=\Tr\circ\rho_V$ its $k$-valued character. We use $K$ itself to denote the left regular module. Write $L_u$ for left multiplication by $u\in K$.
\subsection{The canonical tensor}
Let $H$ be a Hopf algebra of dimension $N$ and put $B=H^*$. We identify $B^*$ with $H$ by evaluation. For an $H$-module $X$ and a $B$-module $Y$, set
\[
U_{X,Y}\coloneqq\sum_i\rho_X(h_i)\ten\rho_Y(h^i)\in\End_k(X\ten Y),\qquad U_X=U_{X,B},
\]
where $(h_i)_{i=1}^N$ and $(h^i)_{i=1}^N$ are dual bases of $H$ and $B$. Thus $U_{X,Y}$ is the action of the canonical tensor on the external tensor product of $X$ and $Y$ as an $H\ten B$-module. The identification $H\ten B\to\End_k(H)$ sending $h\ten f$ to $u\mapsto f(u)h$ is an algebra isomorphism for the convolution product on $\End_k(H)$. The canonical tensor $\sum_i h_i\ten h^i$ corresponds to $\id_H$, whose convolution inverse is $S_H$. In particular, $U_{X,Y}$ is invertible. The corresponding operator $U_{Y,X}$ for $B$ in place of $H$ is conjugate to $U_{X,Y}$ by the flip.
\par For any Hopf algebra $K$ and $K$-module $V$, the diagonal module $K\ten V$ is free of rank $\dim V$. Indeed, the map $u\ten v\mapsto u_{(1)}\ten u_{(2)}v$ is a $K$-module isomorphism from the free $K$-module $K\ten V$ with action on the first factor alone to the diagonal module, with inverse $u\ten v\mapsto u_{(1)}\ten S_K(u_{(2)})v$. Taking characters, as in \cite[proof of Lemma~3.12 (1)]{Sch},  gives
\begin{equation}\label{eq:free}
\chi_K\chi_V=(\dim V)\chi_K\qquad\text{in }K^*.
\end{equation}

\subsection{The regular character}
Assume that $N=\dim H$ is invertible in $k$ and put $e=N^{-1}\chi_B\in H$. By \eqref{eq:free} with $K=V=B$, we have $e^2=e$. Moreover, $\eps_H(e)=N^{-1}\chi_B(1_B)=1_k$. These identities also follow from Larson and Radford \cite[Proposition~5.4(c)]{LR} upon taking $A=H$ and $x=\chi_B$. Taking the partial trace of $U_X$ over $X$ gives $L_{\chi_X}$ on $B$. Consequently,
\begin{equation}\label{eq:ordinary}
\Tr(U_X)=\Tr(L_{\chi_X}\mid B)=\chi_B(\chi_X)=\chi_X(\chi_B)=N\chi_X(e)=N\dim(eX)\cdot 1_k,
\end{equation}
where the last equality uses the idempotence of $\rho_X(e)$. In characteristic zero, Koppen, Meir and Schweigert \cite[Eq.~(3) in the arXiv version]{KMS} used the same idempotent. In the same setting, Zhen, Liu and Yu \cite[proof of Lemma~2.1]{ZLY} obtained the identity $\Tr(L_{\chi_X}\mid B)=N\dim(eX)\cdot 1_k$.
\par For $j\geq1$ write $E_j(X)=\rho_{X^{\ten j}}(e)$, or simply $E_j$ when $X$ is understood. Let $\tau_j$ denote the left cyclic shift
\[
x_1\ten\cdots\ten x_j\longmapsto x_2\ten\cdots\ten x_j\ten x_1.
\]
In particular, $\tau_1=\id_X$. The coefficient of $h_{i_1}\ten\cdots\ten h_{i_j}$ in the iterated coproduct of $e$ is
\begin{equation}\label{iterated_coproduct}
e(h^{i_1}\cdots h^{i_j})=\frac{1}{N}
\chi_B(h^{i_1}\cdots h^{i_j})=\frac{1}{N}\Tr(L_{h^{i_1}}\cdots L_{h^{i_j}}\mid B).
\end{equation}
Therefore for $j\geq 2$, we have
\begin{align*}
\tau_jE_j&=\sum_{i_1,\dots,i_j}e(h^{i_1}\cdots h^{i_j})\tau_j(\rho_X(h_{i_1})\otimes\cdots\otimes\rho_X(h_{i_j}))\\
&=\sum_{i_1,\dots,i_j}e(h^{i_1}\cdots h^{i_j})(\rho_X(h_{i_2})\otimes\cdots\otimes\rho_X(h_{i_j})\otimes\rho_X(h_{i_1}))\tau_j
=E_j\tau_j,    
\end{align*}
where the last equality uses cyclicity of the trace. In particular, $\im E_j$ is stable under $\tau_j$. We use $\im E_j$ only as a vector space with this cyclic action.
\subsection{Brauer traces}
Let $q$ be a prime and put $k=\overline{\F}_q$. Note that $\overline{\F}_q=\bigcup_{m\geq1}\F_{q^m}$. We can fix an isomorphism of $k^\times$ with the group of complex roots of unity of order prime to $q$, written $u\mapsto [u]$, and set $[0]=0$. Indeed, for every prime $\ell\ne q$ and every $s\geq 1$, the residue class of $q$
has finite order $m$ in $(\mathbb Z/\ell^s\mathbb Z)^\times$. Hence,
$\ell^s\mid q^m-1$, and the cyclic group $\mathbb F_{q^m}^\times$
contains a primitive $\ell^s$-th root of unity. For each $\ell\ne q$,
choose primitive roots $u_{\ell,s}\in k^\times$ and
$v_{\ell,s}\in\mathbb C^\times$ of order $\ell^s$ so that
$u_{\ell,s+1}^{\ell}=u_{\ell,s}$ and
$v_{\ell,s+1}^{\ell}=v_{\ell,s}$. These choices are possible because
the $\ell$-th power map from the roots of order dividing $\ell^{s+1}$
onto those of order dividing $\ell^s$ is surjective on both sides.
The assignments $u_{\ell,s}\mapsto v_{\ell,s}$ therefore define an
isomorphism on each $\ell$-primary component. Together they give the
desired isomorphism, since every element of $k^\times$ lies in some
$\mathbb F_{q^m}^\times$ and thus has order prime to $q$. For $r\geq1$, let $\zeta_r$ be a primitive complex $r$-th root of unity and $\Phi_r$ the $r$-th cyclotomic polynomial.
\par For an endomorphism $T$ of a finite-dimensional $k$-vector space and $\lambda\in k$, write $m_T(\lambda)$ for the algebraic multiplicity of $\lambda$, taken to be zero if $\lambda$ is not an eigenvalue. Define the Brauer trace $\BTr$ by
\[
\BTr(T)=\sum_{\lambda}m_T(\lambda)[\lambda],
\]
where the sum is over the distinct eigenvalues of $T$. This is the cyclotomic form of the Brauer trace in \cite[\S 3, p.~263]{Don}. For a matrix over a finite subfield of $k$, we use the same definition after scalar extension. Triangularization shows that $\BTr(T^n)=\sum_\lambda m_T(\lambda)[\lambda]^n$ for every $n\geq1$, even if $T$ has nontrivial Jordan blocks.
\begin{theorem}[Cyclic trace formula]\label{thm:trace}
Let $H$ be a Hopf algebra of dimension $N$ over $\overline{\F}_q$, with $q\nmid N$. For every $H$-module $X$ and every positive integer $n$ prime to $q$, one has the following equality of cyclotomic integers.
\begin{equation}\label{eq:trace}
\BTr(U_X^n)=N\,\BTr(\tau_n\mid\im E_n(X)).
\end{equation}
\end{theorem}
Thus $\BTr(U_X^n)\in N\Z[\zeta_n]$. In particular, taking $n=1$ refines \eqref{eq:ordinary} to the integer identity $\BTr(U_X)=N\dim(eX)$.
\begin{remark}
The hypothesis $q\nmid n$ cannot be omitted. For $H=k$, $X=k^2$ and $n=q$, we have $N=\dim H=1$, $U_X=\rho_X(1_k)\otimes \rho_B(1_k)\simeq\id_{k^2}$, $E_q=\id_{X^{\otimes q}}$ and $\tau_q$ is unipotent, since $(\tau_q-\id_{X^{\otimes q}})^q=\tau_q^q-\id_{X^{\otimes q}}=0$. So the two sides of \eqref{eq:trace} are $2$ and $2^q$, respectively.
\end{remark}
\section{Proof of the cyclic trace formula}\label{sec:prooftrace}
\subsection{A trace congruence for a permutation}\label{sec:cyclic}
Let $F=\F_{q^f}\subset k$, put $t=q^f-1$ and let $\cO=\Z[\zeta_t]$. There is a ring surjection $\cO\to F$ sending $[u]$ to $u$ for every $u\in F$. Indeed, if $g$ generates $F^\times$, then $[g]$ generates the group of $t$-th roots of unity and $g$ is a root of the reduction of the cyclotomic polynomial $\Phi_t$, since $q\nmid t$. Let $\mathfrak q$ be the kernel of this map. For any positive multiple $a$ of $f$, set
\[
m=q^a,\qquad R=\cO/\mathfrak q^{a+1},\qquad \mathfrak m=\mathfrak q R.
\]
The ring $R$ is local with residue field $F$, $q\in\mathfrak m$ and $\mathfrak m^{a+1}=0$. We have $t\mid m-1$ since $f\mid a$. We identify $R/\mathfrak m$ with $F$ via the isomorphism induced by the surjection $\cO\to F$ above. For $x\in R$, denote $\overline{x} = x+\mathfrak m\in F$. For a matrix $A=(A_{ij})_{i\in I,j\in J}$ over $R$, define $\overline A\coloneqq(\overline{A_{ij}})_{i\in I,j\in J}$. We use the same notation for elements of $\cO$ and their images in $R$. In particular, if all eigenvalues of a matrix over $F$ lie in $F$, its Brauer trace lies in $\cO$ and may be reduced to $R$.
\begin{lemma}\label{lem:twist}
Let $\pi$ be a permutation of a finite set $\Omega$ satisfying $\pi^m=1$, acting on $R^\Omega$ by $e_i\mapsto e_{\pi(i)}$. Let $A$ be a matrix over $R$ commuting with $\pi$. Write $\Omega_0$ for the set of fixed points of $\pi$ and $A_{\Omega_0}=(A_{ij})_{i,j\in\Omega_0}$ for the corresponding principal submatrix. If the characteristic polynomial of $\overline{A_{\Omega_0}}$ splits over $F$, then
\begin{equation}\label{eq:twist}
\Tr(\pi A^m)=\BTr(\overline{A_{\Omega_0}})\qquad\text{in }R.
\end{equation}
\end{lemma}
\begin{proof}
Fix a total order on $\Omega$ in which the elements of $\Omega_0$ come first. We first reduce to the case in which $\overline{A_{\Omega_0}}$ is upper triangular. If $\Omega_0=\varnothing$, there is nothing to prove in this step. Otherwise, since the characteristic polynomial of $\overline{A_{\Omega_0}}$ splits over $F$, choose an invertible matrix $T_0$ over $F$ such that $T_0^{-1}\overline{A_{\Omega_0}}T_0$ is upper triangular. Let $T$ be any lift of $T_0$ to $R$. Since $\overline{\det T}=\det T_0\ne 0$ and $R$ is local, $T$ is invertible. Put $\Omega_1=\Omega\setminus\Omega_0$ and let $\pi_1$ be the restriction of $\pi$ to $\Omega_1$. With respect to $R^\Omega=R^{\Omega_0}\oplus R^{\Omega_1}$, write $\pi$ and $A$ in block form and extend $T$ by the identity on $R^{\Omega_1}$ as follows.
\[
\pi=\begin{pmatrix}I&0\\0&\pi_1\end{pmatrix},\qquad A=\begin{pmatrix}A_{\Omega_0}&C\\D&A_{\Omega_1}\end{pmatrix},\qquad P\coloneqq\begin{pmatrix}T&0\\0&I\end{pmatrix}.
\]
Then $P\pi=\pi P$, so $A'=P^{-1}AP$ commutes with $\pi$ and $\pi(A')^m=P^{-1}(\pi A^m)P$. Moreover,
\[
A'=\begin{pmatrix}T^{-1}A_{\Omega_0}T&T^{-1}C\\DT&A_{\Omega_1}\end{pmatrix},\qquad \overline{A'_{\Omega_0}}=T_0^{-1}\overline{A_{\Omega_0}}T_0.
\]
Thus replacing $A$ by $A'$ leaves both sides of \eqref{eq:twist} unchanged, since the ordinary trace and the Brauer trace are invariant under similarity. This reduction does not require $R^{\Omega_0}$ to be $A$-stable.
\par For $w=(i_0,\ldots,i_{m-1})\in\Omega^m$, put $i_m=\pi^{-1}(i_0)$ and $c(w)=\prod_{j=0}^{m-1}A_{i_{j+1},i_j}$. Expanding the trace gives
\[
\Tr(\pi A^m)=\sum_{i_0\in\Omega}(A^m)_{\pi^{-1}(i_0),i_0}=\sum_{w\in\Omega^m}c(w).
\]
Define a permutation $\sigma$ of $\Omega^m$ by
\[
\sigma(w)=(i_1,\ldots,i_{m-1},\pi^{-1}(i_0))=(i_1,\ldots,i_m).
\]
Since $A=\pi A\pi^{-1}$, we have $A_{\pi^{-1}(i),\pi^{-1}(j)}=A_{ij}$ for all $i,j\in\Omega$. The first and last letters of $\sigma(w)$ are $i_1$ and $\pi^{-1}(i_0)$, respectively. Hence,
\[
c(\sigma(w))=\left(\prod_{j=1}^{m-1}A_{i_{j+1},i_j}\right)A_{\pi^{-1}(i_1),\pi^{-1}(i_0)}=\left(\prod_{j=1}^{m-1}A_{i_{j+1},i_j}\right)A_{i_1,i_0}=c(w),
\]
where the last equality uses the commutativity of $R$.
\par In $m$ successive shifts, each letter moves from the first position to the last exactly once. Thus
\[
\sigma^m(w)=(\pi^{-1}(i_0),\ldots,\pi^{-1}(i_{m-1})).
\]
Since $\pi^m=1$, it follows that $\sigma^{m^2}=1$. The size of the $\langle\sigma\rangle$-orbit of $w$ is the least positive integer $d$ such that $\sigma^d(w)=w$. Hence $d\mid m^2=q^{2a}$, so $d=q^b$ for some $0\leq b\leq 2a$. Since $c$ is constant on the orbit of $w$, the orbit contributes $q^b c(w)$ to the trace.
\par If $b>a$, this contribution vanishes since $q^{a+1}=0$ in $R$. If $b\leq a$, then $q^b\mid m$, so $\sigma^m(w)=w$. The formula for $\sigma^m(w)$ shows that every letter of $w$ belongs to $\Omega_0$. Thus $\sigma$ acts on this orbit by ordinary cyclic rotation. For $b=0$, the word $w$ is constant. If $1\leq b\leq a$, then $w$ has least period $q^b$ and consists of $q^{a-b}$ repetitions of a nonconstant word of length $q^b$. Each period, read cyclically, contains a step $i_{j+1}>i_j$. Since $\overline{A_{\Omega_0}}$ is upper triangular, the corresponding factor $A_{i_{j+1},i_j}$ lies in $\mathfrak m$. As $q\in\mathfrak m$ and $q^{a-b}\geq a-b+1$, we obtain
\[
q^b c(w)\in q^b\mathfrak m^{q^{a-b}}\subseteq\mathfrak m^{b+q^{a-b}}=0.
\]
Only the constant words with letters in $\Omega_0$ remain. 

Let $u,v\in R$ and suppose that $u-v\in\mathfrak m^r$ for some integer $r\geq 1$. Then
\[
u^q-v^q=(u-v)\sum_{j=0}^{q-1}u^{q-1-j}v^j\in\mathfrak m^{r+1},
\]
since the sum reduces to $q\bar v^{q-1}=0$ in $F$. For any $x\in R$, we have $x-[\bar x]\in\mathfrak m$. Iterating the above implication $a$ times gives
\[
x^m-[\bar x]^m\in\mathfrak m^{a+1}=0.
\]
Since $t\mid m-1$ and $[\bar x]$ is either zero or a $t$-th root of unity, we obtain $x^m=[\bar x]^m=[\bar x]$. Thus the contribution of the constant words is
\[
\sum_{i\in\Omega_0}A_{ii}^m=\sum_{i\in\Omega_0}[\overline{A_{ii}}]=\BTr(\overline{A_{\Omega_0}}),
\]
where the last equality follows from the upper triangularity of $\overline{A_{\Omega_0}}$ and the empty sum is understood to be zero.
\end{proof}
\subsection{Traces of tensor products}
Let $A_1,\ldots,A_N$ and $D_1,\ldots,D_N$ be endomorphisms of finite free modules $V$ and $W$, respectively, over a commutative ring in which $N$ is invertible. For positive integers $j,s$ define endomorphisms of $V^{\ten j}$ and $V\ten W^{\ten s}$ over this ring by
\begin{align}
P_j&=\frac{1}{N}\sum_{i_1,\ldots,i_j}\Tr(D_{i_1}\cdots D_{i_j})\, A_{i_1}\ten\cdots\ten A_{i_j},\label{eq:P}\\
Q_s&=\sum_{i_1,\ldots,i_s}(A_{i_1}\cdots A_{i_s})\ten D_{i_1}\ten\cdots\ten D_{i_s}.\label{eq:Q}
\end{align}
The indices in both sums range from $1$ to $N$.
\begin{lemma}\label{lem:grid}
With $\tau_j$ the left cyclic shift on $V^{\ten j}$, one has $\tau_j P_j=P_j\tau_j$ and
\begin{equation}\label{eq:grid}
N^s\Tr(\tau_j P_j^s)=\Tr(Q_s^j).
\end{equation}
\end{lemma}
\begin{proof}
The first assertion follows from cyclicity of the trace in \eqref{eq:P}. For $T_1,\ldots,T_j\in\End(V)$ the cyclic trace identity (cf.\ \cite[Lemma~2.3]{KSZ}) takes the following form over the given ring.
\[
\Tr\bigl(\tau_j(T_1\ten\cdots\ten T_j)\bigr)
=\sum_{a_1,\ldots,a_j}\prod_{u=1}^j(T_u)_{a_{u-1},a_u}
=\Tr(T_1\cdots T_j),
\]
where the indices refer to a fixed basis of $V$ and $a_0=a_j$.
\par To prove \eqref{eq:grid}, expand $N^sP_j^s=(NP_j)^s$ using \eqref{eq:P}. For $1\leq v\leq s$, let $(i_{1v},\ldots,i_{jv})$ index the summand chosen from the $v$-th factor $NP_j$, counted from the left. Arranging these $s$ tuples as columns gives a $j\times s$ array $I=(i_{uv})$. In the $u$-th tensor position, the operators multiply in the order $A_{i_{u1}}\cdots A_{i_{us}}$. Thus
\[
N^sP_j^s=\sum_I\left(\prod_{v=1}^s\Tr(D_{i_{1v}}\cdots D_{i_{jv}})\right)\bigotimes_{u=1}^j\bigl(A_{i_{u1}}\cdots A_{i_{us}}\bigr),
\]
where $I$ ranges over all $j\times s$ arrays with entries in $\{1,\ldots,N\}$.

Now expand $Q_s^j$ using \eqref{eq:Q}. For $1\leq u\leq j$, use the $u$-th row $(i_{u1},\ldots,i_{us})$ of $I$ to index the summand chosen from the $u$-th factor $Q_s$. On $V$ the row products $A_{i_{u1}}\cdots A_{i_{us}}$ are multiplied in increasing order of $u$, while on the $v$-th copy of $W$ the resulting product is $D_{i_{1v}}\cdots D_{i_{jv}}$. Hence,
\[
Q_s^j=\sum_I\left(\prod_{u=1}^j(A_{i_{u1}}\cdots A_{i_{us}})\right)\ten\bigotimes_{v=1}^s\bigl(D_{i_{1v}}\cdots D_{i_{jv}}\bigr).
\]
Multiply the first expansion on the left by $\tau_j$ and take traces in both expansions. The cyclic trace identity and the multiplicativity of the trace under tensor products give
\[
N^s\Tr(\tau_j P_j^s)=\sum_I\Tr\left(\prod_{u=1}^j(A_{i_{u1}}\cdots A_{i_{us}})\right)\prod_{v=1}^s\Tr(D_{i_{1v}}\cdots D_{i_{jv}})=\Tr(Q_s^j).\qedhere
\]
\end{proof}
\subsection{Application to the canonical tensor}
\begin{proof}[Proof of Theorem~\ref{thm:trace}]
Fix $n$ as in the theorem and choose a basis of $X$ in addition to the dual bases $(h_i)_{i=1}^N$ and $(h^i)_{i=1}^N$ of $H$ and $B$. Choose a finite subfield $F=\F_{q^f}\subset k$ containing the coefficients of the multiplication, unit, coproduct, counit and antipode of $H$ in the chosen basis, the entries of the matrices $\rho_X(h_i)$, all eigenvalues of $U_X$ and all $n$-th roots of unity. Such a field exists since $k=\overline{\F}_q$. The chosen bases define $F$-forms of the Hopf algebra $H$, its dual $B$ and the $H$-module $X$. We retain the same notation for these forms. Since $q\nmid n$ and $F$ contains all $n$-th roots of unity, we have $n\mid q^f-1$.

Take $a$ to be any positive multiple of $f$ and let $m$ and $R$ be as in Section~\ref{sec:cyclic}. Put $\ell=nm$. Since $q\nmid N$, the integer $N$ is a unit in $R$. Lift $\rho_X(h_i)$ and $L_{h^i}$ arbitrarily to matrices $A_i$ and $D_i$ over $R$, respectively. The operators in \eqref{eq:P} and \eqref{eq:Q} satisfy
\begin{equation}\label{eq:reductions}
\overline{P_j}=E_j,\qquad \overline{Q_s}=U_{X,B^{\ten s}}\sim U_X^{\oplus N^{s-1}},
\end{equation}
where $\sim$ denotes similarity over $F$. The first equality follows from the coefficients of the iterated coproduct of $e$ computed in \eqref{iterated_coproduct}. For the second, the coproduct of $B$ is dual to multiplication in $H$, so
\[
\rho_{B^{\ten s}}(h^i)=\sum_{i_1,\ldots,i_s}h^i(h_{i_1}\cdots h_{i_s})\,L_{h^{i_1}}\ten\cdots\ten L_{h^{i_s}}.
\]
Substituting this expression in $U_{X,B^{\ten s}}$ gives the reduction of \eqref{eq:Q}. Finally, the diagonal $B$-module $B^{\ten s}$ is free of rank $N^{s-1}$, which gives the similarity in \eqref{eq:reductions}.

Apply Lemma~\ref{lem:grid} with $j=\ell$ and $s=m$. On the right of \eqref{eq:grid} apply Lemma~\ref{lem:twist} with $\pi=1$ and $A=Q_m^n$. By \eqref{eq:reductions} and the choice of $F$, the characteristic polynomial of $\overline{Q_m}^{\,n}$ splits over $F$. Hence,
\begin{equation}\label{eq:right}
\Tr(Q_m^\ell)=\Tr((Q_m^n)^m)=\BTr(\overline{Q_m}^{\,n})=N^{m-1}\BTr(U_X^n)\qquad\text{in }R.
\end{equation}
For the left side of \eqref{eq:grid} take
\[
\pi=\tau_\ell^{1-m},\qquad A=\tau_\ell P_\ell.
\]
These operators commute by Lemma~\ref{lem:grid}. Since $n\mid m-1$ and $\ell=nm$, we have $\pi^m=\tau_\ell^{m(1-m)}=1$ and $\pi A^m=\tau_\ell P_\ell^m$.
\par Let $x_1,\ldots,x_d$ be the chosen basis of $X$. For $j\geq1$ and a word $I=(u_1,\ldots,u_j)\in\{1,\ldots,d\}^j$, write $x_I=x_{u_1}\ten\cdots\ten x_{u_j}$. We use the same words to index the tensor basis over $R$ and write $\tau_j$ also for the left cyclic shift on words of length $j$. Since $\gcd(m,m-1)=1$ and $n\mid m-1$, we have $\gcd(\ell,m-1)=n$. Thus a word of length $\ell$ is fixed by $\pi=\tau_\ell^{1-m}$ if and only if it is fixed by $\tau_\ell^n$. The fixed words are therefore precisely the words $I^m$ obtained by concatenating $m$ copies of a word $I$ of length $n$. For each such $I$, we have $x_{I^m}=x_I^{\ten m}$ and $\tau_\ell(I^m)=(\tau_n I)^m$.
\par To compute the principal submatrix of $\overline{P_\ell}$ indexed by the fixed words, we first express the entries of $E_j=\overline{P_j}$ as normalized traces of products of blocks of $U_X$. Relative to the decomposition $X\ten_F B=\bigoplus_{v=1}^d(x_v\ten_F B)$, the operator $U_X=\sum_{i=1}^N\overline{A_i}\ten\overline{D_i}$ has blocks $T_{uv}\in\End_F(B)$ given by
\[
U_X(x_v\ten b)=\sum_{u=1}^d x_u\ten T_{uv}(b),\qquad T_{uv}=\sum_{i=1}^N(\overline{A_i})_{uv}\,\overline{D_i}\qquad(b\in B).
\]
For words $I=(u_1,\ldots,u_j)$ and $J=(v_1,\ldots,v_j)$ of length $j$, put $T_{I,J}=T_{u_1v_1}\cdots T_{u_jv_j}$. Reducing \eqref{eq:P} modulo $\mathfrak m$ and computing the coefficient of $x_I$ in $E_j x_J$ gives
\[
(E_j)_{I,J}=
(\overline{P_j})_{I,J}=N^{-1}\sum_{i_1,\ldots,i_j}\Tr(\overline{D_{i_1}}\cdots \overline{D_{i_j}})\, (\overline{A_{i_1}})_{u_1v_1}\cdots (\overline{A_{i_j}})_{u_jv_j}=
N^{-1}\Tr(T_{I,J}).\]
In particular, if $I,J$ have length $n$, then $T_{I^m,J^m}=T_{I,J}^m$. It follows that
\begin{equation}\label{eq:fixed}
(E_\ell)_{I^m,J^m}=N^{-1}\Tr(T_{I,J}^m)
=\bigl(N^{-1}\Tr(T_{I,J})\bigr)^m=(E_n)_{I,J}.
\end{equation}
Here $\Tr(T^m)=\Tr(T)^m$ by triangularization over $k$, and $x^m=x$ for $x\in F$. Since $\tau_\ell^{-1}(I^m)=(\tau_n^{-1}I)^m$, equation~\eqref{eq:fixed} gives \[(\overline A)_{I^m,J^m}=(\tau_\ell\overline{P_\ell})_{I^m,J^m}=(E_\ell)_{(\tau_n^{-1}I)^m,J^m}=(E_n)_{\tau_n^{-1}I,J}=(\tau_n E_n)_{I,J}.\] Under the identification $I^m\leftrightarrow I$, the principal submatrix of $\overline A$ indexed by the fixed words is therefore the matrix of $\tau_n E_n$ in the tensor basis of $X^{\ten n}$. On $\im E_n$ this operator acts as $\tau_n$, and on $\ker E_n$ it acts as zero. Since $F$ contains all $n$-th roots of unity, the characteristic polynomial of $\tau_n E_n$ splits over $F$. Lemma~\ref{lem:twist} yields
\begin{equation}\label{eq:left}
\Tr(\tau_\ell P_\ell^m)=\BTr(\tau_n E_n)=\BTr(\tau_n\mid\im E_n)\qquad\text{in }R.
\end{equation}
Substituting \eqref{eq:right} and \eqref{eq:left} in \eqref{eq:grid} gives
\[
N^{m-1}\bigl(\BTr(U_X^n)-N\,\BTr(\tau_n\mid\im E_n)\bigr)=0\qquad\text{in }R.
\]
Since $N$ is a unit in $R$, the difference in parentheses lies in $\mathfrak q^{a+1}$ in $\cO$. This difference is independent of $a$ and of the matrix lifts, since $F$ and $u\mapsto[u]$ were fixed at the outset. The Krull intersection theorem in the localization $\cO_{\mathfrak q}$ of $\cO$ at the maximal ideal $\mathfrak q$ and the inclusion $\cO\subseteq\cO_{\mathfrak q}$ give $\bigcap_{a>0,\,f\mid a}\mathfrak q^{a+1}=0$. This proves \eqref{eq:trace}.
\end{proof}
\section{Hopf algebras of prime dimension}\label{sec:prime}
\subsection{Prime divisors of eigenvalue orders}
We work over $k=\overline{\F}_q$ and use the notation of Section~\ref{sec:identity}. The order of a nonzero eigenvalue is its multiplicative order in $k^\times$. Throughout this subsection $N=\dim H$ is arbitrary subject to $q\nmid N$. Set $r=\dim (eH)$, the rank of $L_e$ on $H$.
\begin{lemma}\label{lem:rank}
If $N>1$, then $0<r<N$.
\end{lemma}
\begin{proof}
Since $\eps_H(e)=1$, we have $r>0$. If $r=N$, then left multiplication by $e$ is a surjective idempotent, so $e=1_H$. Since $1_H=\eps_B$, equation~\eqref{eq:free} then gives
\[
\chi_Y=(\dim Y)\eps_B
\]
for every simple $B$-module $Y$. Over an algebraically closed field of arbitrary characteristic, the characters of pairwise nonisomorphic simple modules of a finite-dimensional algebra are linearly independent. Indeed, a lift of a diagonal matrix unit in one factor of the semisimple quotient has trace one on the corresponding simple module and zero on the others. Hence the trivial module $k$ is the only simple $B$-module up to isomorphism.
\par Thus $J=\rad B=\ker\eps_B$ is a nonzero nilpotent ideal. Since $J\ne J^2$, choose $x\in J\setminus J^2$ and $\alpha\in B^*$ vanishing on $k1_B+J^2$ with $\alpha(x)=1$. Since $(u-\eps_B(u)1_B)(v-\eps_B(v)1_B)\in J^2$ and $\alpha(1_B)=0$, we have
\[
\alpha(uv)=\eps_B(u)\alpha(v)+\alpha(u)\eps_B(v)\qquad(u,v\in B).
\]
As $\Delta_B$ is an algebra map, $\partial=(\id\ten\alpha)\Delta_B$ is a derivation of $B$, and $\eps_B(\partial x)=1$. Consequently, $[\partial,L_x]=L_{\partial x}$ has trace $N\cdot1_k$, since $\eps_B(\partial x-1_B)=0$ and   $\partial x-1_B\in J$ is nilpotent. This contradicts the vanishing of the trace of a commutator since $q\nmid N$.
\end{proof}
\par We record how algebraic multiplicities behave under passage to simple modules. For a module $V$ and a simple module $X$ over the same algebra, write $[V:X]$ for the composition multiplicity of $X$ in $V$. For any $H$-module $V$, $B$-module $W$, integer $s\geq1$ and $\lambda\in k$, we have
\begin{equation}\label{eq:mult}
m_{U_{V,W}^s}(\lambda)=\sum_{X,Y}[V:X][W:Y]\,m_{U_{X,Y}^s}(\lambda),
\end{equation}
where $X,Y$ run through representatives of the simple $H$- and $B$-modules, respectively. Indeed, for module maps $f\colon V\to V'$ and $g\colon W\to W'$ we have $(f\ten g)U_{V,W}=U_{V',W'}(f\ten g)$. Thus a composition series in either variable gives a filtration preserved by the operator, with the induced operators given by the canonical tensor on the subquotients. Equation~\eqref{eq:mult} follows by multiplying characteristic polynomials along the two filtrations.
\begin{proposition}\label{prop:order}
If $p$ is a prime divisor of $N$ and $p\nmid r$, then $U_{X,Y}$ has an eigenvalue of order divisible by $p$ for some simple $H$-module $X$ and some simple $B$-module $Y$.
\end{proposition}
\begin{proof}
Suppose otherwise. By \eqref{eq:mult} applied to the two regular modules, every eigenvalue of $U_H=U_{H,B}$ has order prime to $p$. Let $u$ be the least common multiple of these orders.
\par By \eqref{eq:trace} with $n=1$ we have $\BTr(U_H)=Nr$. Applying the $\Q$-automorphism of $\Q(\zeta_u)$ sending $\zeta_u$ to $\zeta_u^p$ gives $\BTr(U_H^p)=Nr$. Now $p\ne q$ as $q\nmid N$, so \eqref{eq:trace} with $n=p$ gives
\[
\BTr(\tau_p\mid\im E_p(H))=r.
\]
Counting eigenvalues with algebraic multiplicity, we may write the left-hand side as a sum of $p$-th roots of unity. Reducing in $\Z[\zeta_p]$ by the homomorphism to $\F_p$ sending $\zeta_p$ to $1$ gives
\[
r\equiv\dim\im E_p(H)=N^{p-1}r\equiv0\pmod p,
\]
since the diagonal $H$-module $H^{\ten p}$ is free of rank $N^{p-1}$ and any $H$-module isomorphism $H^{\ten p}\to H^{\oplus N^{p-1}}$ carries $\im E_p(H)$ onto $(eH)^{\oplus N^{p-1}}$. This contradicts the assumption that $p\nmid r$.
\end{proof}
\subsection{Eigenvalue multiplicities in prime dimension}
\begin{proof}[Proof of Theorem~\ref{thm:main} over $\overline{\F}_q$]
Suppose that $N=p$ is prime and $p\ne q$. Lemma~\ref{lem:rank} gives $0<r<p$, so Proposition~\ref{prop:order} applies.

The set $\mathcal P$ is nonempty, consisting of the pairs $(V,W)$ of simple $H$- and $B$-modules, taken up to isomorphism, for which $U_{V,W}$ has an eigenvalue of order divisible by $p$. Put
\[
d=\min_{(V,W)\in\mathcal P}\min\{\dim V,\dim W\}.
\]
The flip identifies $\mathcal P$ with the corresponding set for $B$ in place of $H$, interchanging the two coordinates. After interchanging $H$ and $B$ if necessary, fix $(X,Y)\in\mathcal P$ with $\dim X=d$.

Let $Z$ range over representatives of the simple $B$-modules and put $b_Z=[B:Z]$. As a left $B$-module, the quotient $B/\rad B\simeq\prod_Z\End_k(Z)$ contains $\dim Z$ copies of each $Z$. Thus
\begin{equation}\label{eq:lower}
b_Z\geq\dim Z.
\end{equation}
Since $X$ is simple, \eqref{eq:mult} becomes
\begin{equation}\label{eq:spectrum}
m_{U_X^s}(\lambda)=\sum_Z b_Z\,m_{U_{X,Z}^s}(\lambda)\qquad(s\geq1,\ \lambda\in k).
\end{equation}
\par Write the least common multiple of the orders of the eigenvalues of $U_X$ as $np^c$, where $\gcd(n,pq)=1$. By \eqref{eq:lower} and \eqref{eq:spectrum} with $s=1$, every eigenvalue of $U_{X,Y}$ occurs in $U_X$, so  $c\geq1$ for $(X,Y)\in \mathcal P$. Moreover, all eigenvalues of $U_X^n$ are $p^c$-th roots of unity, and at least one is primitive. Indeed, the maximum of the $p$-adic valuations of the eigenvalue orders of $U_X$ is $c$, so some eigenvalue $\lambda$ of $U_X$ has order $v p^c$ with $v\mid n$. Then
\[
\ord(\lambda^n)=\frac{v p^c}{\gcd(v p^c,n)}=p^c.
\]
Applying Theorem~\ref{thm:trace} and comparing cyclotomic fields as in \cite[proof of Corollary~3.2(1)]{KSZ}, we obtain
\begin{equation}\label{eq:intersection}
\BTr(U_X^n)\in\Q(\zeta_{p^c})\cap\Q(\zeta_n)=\Q.
\end{equation}
Indeed, the left side of \eqref{eq:trace} is a sum of $p^c$-th roots of unity, whereas the right side is $p$ times a sum of $n$-th roots. The compositum $\Q(\zeta_{np^c})$ of the two fields has degree equal to the product of the two degrees by the multiplicativity of Euler's totient function.
\par Let $\xi\in k^\times$ be given by $[\xi]=\zeta_{p^c}$. Put $M_j=m_{U_X^n}(\xi^j)$ for $0\leq j<p^c$. Then
\begin{equation}\label{eq:positive}
M_0\geq db_k\geq d,\qquad
j\ne0,\ M_j>0\ \Longrightarrow\ M_j\geq d.
\end{equation}
The first bound follows from $U_{X,k}=\id_X$ under the identification $X\ten k\simeq X$, and so 
$$M_0=m_{U_X^n}(1_k)\geq  b_k\,m_{U_{X,k}^n}(1_k)=b_k\,\dim X=db_k.$$ 
For the second, take $j\ne0$ with $M_j>0$ and let $Z$ be any simple module contributing to $M_j$ in \eqref{eq:spectrum} with $s=n$. Namely, some eigenvalue of $U_{X,Z}$ has $n$-th power $\xi^j\ne1$. Then its order divides $np^c$ by \eqref{eq:spectrum} with $s=1$, but does not divide $n$. Hence, $p$ divides its order, so $(X,Z)\in\mathcal P$ and $M_j\geq b_Z\geq\dim Z\geq d$ by the choice of $d$.

Put $h=p^{c-1}$ and $T=\BTr(U_X^n)$. By \eqref{eq:intersection}, $T\in\Q$. Since $[\xi]=\zeta_{p^c}$, the definition of the Brauer trace gives $T=\sum_{j=0}^{p^c-1}M_j\zeta_{p^c}^j$. Thus the polynomial
\[
P(z)=\sum_{j=0}^{p^c-1}M_jz^j-T\in\Q[z]
\]
vanishes at $\zeta_{p^c}$. It follows that $P(z)=\Phi_{p^c}(z)Q(z)$ for some $Q(z)\in\Q[z]$. Since $\deg P\leq ph-1$ and $\deg\Phi_{p^c}=(p-1)h$, we have $\deg Q<h$. Writing $Q(z)=\sum_{i=0}^{h-1}a_i z^i$, we obtain
\[
P(z)=\left(\sum_{u=0}^{p-1}z^{uh}\right)\left(\sum_{i=0}^{h-1}a_i z^i\right)=\sum_{u=0}^{p-1}\sum_{i=0}^{h-1}a_i z^{i+uh}.
\]
Every integer $0\leq j<p^c$ has a unique expression $j=i+uh$ with $0\leq i<h$ and $0\leq u<p$. Comparing coefficients of $z^{i+uh}$ in the two expressions for $P(z)$ gives
\[
M_0-T=a_0,\qquad M_{i+uh}=a_i\quad\text{for }0\leq i<h,\ 0\leq u<p,\ i+uh>0.
\]

Since $U_X^n$ has an eigenvalue of order $p^c$, we may fix $j_0$ with $1\leq j_0<p^c$ such that $M_{j_0}>0$ and $\ord(\xi^{j_0})=p^c$. The equality $\ord(\xi^{j_0})=p^c/\gcd(p^c,j_0)$ implies $p\nmid j_0$, and \eqref{eq:positive} gives $M_{j_0}\geq d$.

Suppose that $c\geq2$. Write $j_0=i_0+u_0h$ with $0\leq i_0<h$ and $0\leq u_0<p$. Since $p\mid h$ and $p\nmid j_0$, we have $i_0>0$. Hence, all $p$ indices $i_0+uh$ with $0\leq u<p$ are positive, and the coefficient identities above give
\[
M_{i_0+uh}=a_{i_0}=M_{j_0}\qquad(0\leq u<p).
\]
These indices are pairwise distinct. Thus, by \eqref{eq:positive},
\[
pd=\sum_{j=0}^{p^c-1}M_j\geq M_0+\sum_{u=0}^{p-1}M_{i_0+uh}=M_0+pM_{j_0}\geq(p+1)d,
\]
a contradiction. Hence, $c=1$ and $h=1$. The same coefficient identities now give $M_j=a_0=M_{j_0}\geq d$ for every $1\leq j<p$. Since $M_0\geq d$ and $\sum_{j=0}^{p-1}M_j=pd$, we conclude that
\begin{equation}\label{eq:equalmult}
M_0=M_1=\cdots=M_{p-1}=d.
\end{equation}

By \eqref{eq:positive} and \eqref{eq:equalmult}, we have $d=M_0\geq db_k\geq d$, so $b_k=1$. Taking $s=n$ and $\lambda=1_k$ in \eqref{eq:spectrum}, we see that the trivial module contributes $b_k\dim X=d=M_0$ and hence accounts for the entire multiplicity of the eigenvalue $1_k$ in $U_X^n$. Let $Z$ be any nontrivial simple $B$-module and choose an eigenvalue of $U_{X,Z}^n$. This eigenvalue is different from $1_k$, so $(X,Z)\in\mathcal P$ by the argument proving \eqref{eq:positive}. Its multiplicity in $U_X^n$ is at least $b_Z$ by \eqref{eq:spectrum} and equals $d$ by \eqref{eq:equalmult}. Therefore,
\[
d\leq\dim Z\leq b_Z\leq d.
\]
This proves $b_Z=\dim Z$ for every simple $B$-module, including the trivial one. Hence,
\[
\dim B=\sum_Z b_Z\dim Z=\sum_Z(\dim Z)^2=\dim(B/\rad B),
\]
so $B$ is semisimple.

We can fix a nontrivial simple $B$-module $Z$, for example the chosen $Y$, since $(X,Y)\in\mathcal P$, while $(X,k)\notin \mathcal P$ as $U_{X,k}=\id_X$ only has eigenvalue $1_k$. Let $Z^*$ denote its left dual, with action $(b\cdot f)(z)=f(S_B(b)z)$. By the duality adjunction and Schur's lemma,
\[
\Hom_B(Z^*\ten Z,k)\simeq\End_B(Z)\simeq k.
\]
Here $t\in\End_B(Z)$ corresponds to the linear form $f\ten z\mapsto f(t(z))$. Since $B$ is semisimple, $Z^*\ten Z$ is completely reducible and the trivial module occurs exactly once in $Z^*\ten Z$. All other simple constituents have dimension $d$ and $\dim (Z^*\otimes Z)=d^2$, so $d\mid d^2-1$, i.e. $d=1$. It follows that $B\simeq k^p$ as an algebra. The coordinate projections $B\to k$ form a basis of grouplike elements of $H$. They form a group of order $p$, necessarily cyclic. Thus $H\simeq k[C_p]$ as Hopf algebras. This conclusion is unchanged by the initial interchange of $H$ and $B$, since the $p$ distinct multiplicative characters of $C_p$ form a basis of $k[C_p]^*$ and hence $k[C_p]^*\simeq k[C_p]$.
\end{proof}
\subsection{Specialization}
\begin{proof}[Completion of the proof of Theorem~\ref{thm:main}]
Let $H$ be a Hopf algebra of prime dimension $p$ over an algebraically closed field $k$ of characteristic different from $p$, and put $B=H^*$. We claim that $B$ is commutative and that its trace form
\[
(u,v)\longmapsto\Tr(L_uL_v\mid B)
\]
is nondegenerate. Both assertions hold when $k=\overline{\F}_q$ for a prime $q\ne p$. Indeed, by the preceding subsection, $H\simeq k[C_p]$, so $B$ is the algebra of $k$-valued functions on $C_p$. The characteristic functions of singletons form a basis of pairwise orthogonal primitive idempotents, and the Gram matrix of the trace form in this basis is the identity.
\par To prove the claims for general $k$, fix a basis $b_1,\ldots,b_p$ of $B$ and write $b_i b_j=\sum_{\ell=1}^p c_{ij}^{\ell}b_\ell$. Let $A_0\subseteq k$ be the subring generated by $1/p$ and the structure constants of the multiplication, unit, coproduct, counit and antipode of $B$ in this basis.
\par We choose the coefficient ring so that any failure of commutativity persists under specialization. Since
\[
[b_i,b_j]=\sum_{\ell=1}^p(c_{ij}^{\ell}-c_{ji}^{\ell})b_\ell,
\]
$B$ is commutative if and only if all the differences $c_{ij}^{\ell}-c_{ji}^{\ell}$ vanish. In this case, set $A=A_0$. Otherwise, fix a nonzero difference $a=c_{ij}^{\ell}-c_{ji}^{\ell}$ and set $A=A_0[a^{-1}]\subseteq k$. Then $a$ is a unit in $A$ and hence remains nonzero in every residue field of $A$.
\par In either case $A$ is a finitely generated $\Z$-algebra. The Hopf algebra axioms are polynomial identities in the structure constants. Since $A\hookrightarrow k$ is injective, these identities hold over $A$. Thus the given structure maps make the free $A$-module $B_A=\bigoplus_{i=1}^p Ab_i$ into a Hopf algebra over $A$ satisfying $B_A\ten_A k\simeq B$ as Hopf algebras.
\par Choose a maximal ideal $\mathfrak m$ of $A$ and put $F=A/\mathfrak m$. The field $F$ is finitely generated as a ring. If it had characteristic zero, it would also be a finitely generated $\Q$-algebra and hence a 
finite extension of $\Q$ by Zariski's lemma. The finitely many ring generators would then be integral over $\Z[1/M]$ for some positive integer $M$, obtained by taking a common denominator for the coefficients of their monic minimal polynomials. Thus $F$ would be integral over $\Z[1/M]$. This is impossible, since for any prime $\ell\nmid M$ a monic polynomial relation for $1/\ell$ over $\Z[1/M]$ would imply $1\in\ell\Z[1/M]$. Thus $F$ has positive characteristic $q$, and $q\ne p$ since $p$ is a unit in $A$. By Zariski's lemma, $F$ is a finite extension of $\F_q$.
\par Let $\overline F$ be an algebraic closure of $F$ and put $B_0=B_A\ten_A\overline F$, via $A\to F\hookrightarrow\overline F$. Since $B_A$ is free of rank $p$ over $A$, the Hopf algebra $B_0$ has dimension $p$ over $\overline F\simeq\overline{\F}_q$. Applying the result of the preceding subsection to $B_0^*$ and dualizing, we obtain
\[
B_0^*\simeq\overline F[C_p],\qquad B_0\simeq\overline F^{C_p}
\]
as Hopf algebras. In particular, $B_0$ is commutative and its trace form is nondegenerate.
\par Write $\bar b_i=b_i\ten 1\in B_0$ and denote reduction modulo $\mathfrak m$ by a bar. If $B$ were noncommutative, the coefficient of $\bar b_\ell$ in $[\bar b_i,\bar b_j]$ for the indices chosen above would be $\bar a\ne0$, contradicting the commutativity of $B_0$. Hence, $B$ is commutative.
\par Let $G=(\Tr(L_{b_i}L_{b_j}\mid B))_{1\leq i,j\leq p}$. The matrices of the $L_{b_i}$ in the chosen basis have entries in $A$ and reduce to the matrices of the $L_{\bar b_i}$ in the basis $\bar b_1,\ldots,\bar b_p$ of $B_0$. Thus $G$ has entries in $A$, and $\overline G$ is the Gram matrix of the trace form of $B_0$ in this basis. It follows that $\overline{\det G}=\det\overline G\ne0$. Hence, $\det G\ne0$ in $k$, proving the second claim.

Let $x\in B$ be nilpotent. Since $B$ is commutative, $xy$ is nilpotent for every $y\in B$. Thus $L_xL_y=L_{xy}$ is nilpotent, so $\Tr(L_xL_y\mid B)=0$ for all $y\in B$. Nondegeneracy gives $x=0$. Hence, $B$ is reduced, that is, it has no nonzero nilpotent elements. Since the Jacobson radical of a finite-dimensional algebra is nilpotent, $\rad B=0$. As $k$ is algebraically closed, the commutative semisimple algebra $B$ is a product of copies of $k$. Since $\dim B=p$, we obtain $B\simeq k^p$ as $k$-algebras.
\par Under this identification, the $p$ coordinate projections form a basis of $B^*=H$ and are precisely the $k$-algebra homomorphisms $B\to k$. These are exactly the grouplike elements of $H$, which form a group of order $p$ and hence a cyclic group. Sending a generator of $C_p$ to a generator of this group induces a Hopf algebra isomorphism $k[C_p]\to H$.
\end{proof}
\par

\addvspace{1.35\baselineskip}
\noindent\begin{minipage}{\linewidth}
{\normalfont\Large\bfseries\raggedright Acknowledgements\par}
\bigskip
\noindent 
Guo is supported by National Natural Science Foundation of China (12471024),
and Li is supported by 
Basic and Applied Basic Research Foundation of Guangdong Province (2026A1515012750).
\end{minipage}\par

\addvspace{1.35\baselineskip}
\noindent\begin{minipage}{\linewidth}
{\normalfont\Large\bfseries\raggedright Declaration of generative AI and AI-assisted technologies in the manuscript preparation process\par}
\bigskip
\noindent We used ChatGPT 6.3 Astra to assist us in developing and checking the proofs of the cyclic trace formula and the classification theorem, reviewing the relevant literature, and drafting and revising the manuscript. We take full responsibility for the mathematical claims, proofs, references, and final text of the manuscript.
\end{minipage}\par

\end{document}